\documentclass[11pt]{article}

\usepackage{lineno}

\usepackage[T1]{fontenc}
\usepackage[utf8]{inputenc}
\usepackage[a4paper,margin=2.7cm]{geometry}
\usepackage{amsmath,amssymb,amsthm,mathtools}
\usepackage{booktabs}
\usepackage{array}
\usepackage{microtype}
\usepackage[hidelinks]{hyperref}

\usepackage[percent]{overpic}
\usepackage{float}
\usepackage{multirow}
\usepackage{comment}
\usepackage{xcolor}
\usepackage[normalem]{ulem}
\usepackage{graphicx}

\newcommand{\redsout}[1]{{\color{red}\sout{#1}}}

\newtheorem{theorem}{Theorem}[section]
\newtheorem{lemma}[theorem]{Lemma}
\newtheorem{proposition}[theorem]{Proposition}
\newtheorem{corollary}[theorem]{Corollary}

\theoremstyle{definition}
\newtheorem{example}[theorem]{Example}

\theoremstyle{remark}
\newtheorem{remark}[theorem]{Remark}

\newcommand{\R}{\mathbb{R}}
\newcommand{\Hq}{\mathbb{H}}
\newcommand{\DualH}{\mathbb{D}\mathbb{H}}
\newcommand{\ImH}{\operatorname{Im}\mathbb{H}}
\newcommand{\IM}{\mathop{\rm Im}}
\newcommand{\RE}{\mathop{\rm Re}}
\newcommand{\eps}{\varepsilon}
\newcommand{\crr}{\operatorname{cr}}
\newcommand{\drr}{\operatorname{dr}}

\title{Sphericity Characterization for Oriented Planes in Laguerre Geometry}

\author{
Ru\v{z}ica Rasoulzadeh-Miji\'c
\thanks{
Institute of Discrete Mathematics and Geometry, TU Wien, Vienna, Austria.
E-mail: \mbox{\texttt{ruzica.mijic.95@gmail.com}}
}
}

\date{}

\begin{document}

\maketitle


\begin{abstract}
In our previous work, we introduced a diagonal-ratio for five oriented planes, represented by special unit dual quaternions. We showed that a permutation property of this ratio is a necessary condition for oriented contact with a common sphere. In this paper, we prove that it is also a sufficient condition, provided four of the planes touch a unique sphere.
 This additional assumption establishes the analogy with the Möbius setting and reflects a fundamental difference between the two geometries: while four points always lie on at least one common sphere in Möbius geometry, four oriented planes may touch no sphere, a unique sphere, or a one-parameter family of spheres in the Laguerre sense. We further show by an explicit example that without the additional assumption the converse does not hold in general, and explain the degenerate cases. We combine the resulting criterion with our previous cross-ratio classification of four planes to obtain a complete classification of the possible numbers of common spheres for five oriented planes in terms of cross- and diagonal-ratios.
\end{abstract}



\section{Introduction}

A classical characterization in M\"obius geometry states that four points lie on a common circle if and only if their complex, respectively quaternionic, cross-ratio is real \cite{Cieslinski, Yaglom}. In our previous paper \cite{1stPaper}, we extended this idea to five points in three-dimensional space by introducing a ratio involving the edges and diagonals of a pentagon, which we called the \emph{diagonal-ratio}. We proved that five points lie on a common sphere if and only if the diagonal-ratio does not change under a certain reversal of the order of the points.

We then investigated the dual setting in Laguerre geometry, where points on spheres are replaced by oriented planes in oriented contact with oriented spheres. After identifying oriented planes with special unit dual quaternions, we obtained the corresponding diagonal-ratio and proved one direction of the expected statement: five planes touching a common sphere satisfy the same permutation property. The converse, however, remained open.

The reason why the Laguerre geometric situation is different already appears for four objects. In Möbius geometry four points in $\R^3$ always lie on at least one common sphere (including planes as generalized spheres). Four oriented planes, on the other hand, may touch a one-parameter family of spheres (i.e., a cone), a unique sphere, or no common sphere at all. In \cite{1stPaper} we characterized these three cases by the shape of their cross-ratio.

In the present paper we establish a complete sphericity criterion for five oriented planes in terms of the diagonal-ratio permutation property, under the additional assumption that four of the five planes touch a unique sphere. This assumption is not merely a technical restriction, but truly makes the diagonal-ratio criterion analogous to the Möbius case, where four non-concyclic points determine a unique sphere. 
Under it, the statement has the same interpretation in both sphere geometries: The diagonal-ratio remains unchanged under the relevant reversal if and only if the fifth object is incident with the sphere determined by the first four. The difference is that in Laguerre geometry the existence of such a sphere cannot be taken for granted.

We then investigate what happens when this assumption is dropped. We examine an explicit five-plane configuration for which the diagonal-ratio permutation property holds although the five planes do not touch a common sphere. This shows that the unrestricted converse of the diagonal-ratio permutation criterion does not hold in general. The same five-plane configuration exhibits both degenerate cases of the four-plane classification: one choice of four of the planes touches infinitely many spheres, whereas another choice touches no common sphere.


Finally, we combine the new result with our previous cross-ratio classification and obtain a complete distinction of the possible numbers of common spheres for five oriented planes.

\section{Preliminaries}

Since this work is a continuation of \cite{1stPaper}, we keep the notation used there and recall only the notions and results needed for this paper. For classical background on Möbius and Laguerre geometry, see for example \cite{Blaschke}.
A fundamental difference is the notion of a sphere: In Möbius geometry, spheres include planes, whereas in Laguerre geometry, oriented spheres include points (as spheres of radius zero). Since our focus is on Laguerre geometry, in the following we use ``sphere'' in the latter sense and ``M-sphere'' when referring to the Möbius setting.

\subsection{Quaternions, dual quaternions and oriented planes}

The skew field of \emph{quaternions} $\Hq$ is usually written in terms of the imaginary units $i, j, k$ in the form $r + i v_1 + j v_2 + k v_3 \in \Hq$, with $r, v_1, v_2, v_3 \in \R$.
For our purposes, it will be convenient to represent quaternions as elements of $\R \times \R^3$ in the form
\begin{equation*}
  \Hq = \{[r, v] \mid r \in \R, v \in \R^3\},
\end{equation*}
where $[r, v]$ with $v = (v_1, v_2, v_3)$ corresponds to 
$r + i v_1 + j v_2 + k v_3$. 
The first component $r = \RE q$ of a
quaternion $q = [r, v]$ is called \emph{real part} and the second
component $v = \IM q$ is called \emph{imaginary part}.
The addition in this notation of $\Hq$ reads $[r, v] + [s, w] = [r + s, v
+ w]$, and the multiplication reads $[r, v] \cdot [s, w] = [rs - \langle v, w\rangle, r w + s v + v \times w]$, 
where $\langle \cdot, \cdot \rangle$ is the Euclidean scalar product in $\R^3$ and $\times$ is the cross product \cite[Chap.~12]{Altmann}. The \emph{conjugation} of
$q = [r, v]$ is $\overline{q} = [r, -v]$ and the \emph{norm} of $q$ is
defined by $|q| = \sqrt{q \bar q}$. For every $q \in \Hq \setminus \{ 0
\}$ its \emph{inverse} is given by $q^{-1} = \overline{q}/|q|^2$.
We denote the purely imaginary quaternions by 
$\IM \Hq = \{q \in \Hq \mid q = [0, v],\ \text{with}\ v \in \R^3\}$.
To express points and vectors of $\R^3$ with quaternions we identify
$\R^3$ with $\IM \Hq$ via $v \leftrightarrow [0, v]$, and write $v$ instead of $[0,v]$ whenever there is no ambiguity. Note that for $v \in \ImH$ the identity $v^2=-|v|^2$ holds, which we will use frequently. Furthermore, two quaternions commute if and only if their imaginary parts are linearly dependent.

The dual quaternions
\[
 \DualH
 =
 \{q+\eps p\mid p,q\in\Hq,\ \eps^2=0\}
\]
form a skew ring. For a dual quaternion $d = q + \eps p \in \DualH$, we call $q$ its \emph{quaternion-part} and $p$ its \emph{dual part}. We will also sometimes refer to $\IM q$ as \emph{vector-part}. 
If $q \neq 0$, then $d$ is invertible with $ d^{-1} = q^{-1} (1 - \eps p q^{-1})$ \cite[Sec.~2.2]{BekarYayli}.
Among the different conjugations of dual quaternions, the one we will need is the \emph{total conjugate}
\[
d^\diamond:=\overline q-\eps\overline p.
\]
This conjugation is involutive and reverses the order of products, i.e.
\begin{equation} \label{conj:involutivity}
(d^\diamond)^\diamond=d,
\end{equation}
\begin{equation} \label{conj:of:product}
(d_1 d_2)^\diamond=d_2^\diamond d_1^\diamond
\end{equation}
(see for example \cite{BekarYayli}). The latter property also yields
\begin{equation} \label{conj:of:inv}
(d^{-1})^\diamond=(d^\diamond)^{-1}.
\end{equation}

To represent oriented planes in three-dimensional Laguerre geometry, we use the subset
\[
 \mathcal S
 :=
 \{
 [0,n]+\eps d
 \mid
 n\in\R^3,\ |n|=1,\ d\in\R
 \},
\]
whose elements are invertible and were called \emph{special unit dual quaternions} in \cite{1stPaper}.
Each oriented plane in $\R^3$ can be represented by a pair $(n, d)$ which encodes its oriented unit normal vector $n$ and its oriented distance $d$ from the origin. Then the two pairs $(n, d)$ and $(-n, -d)$ describe the same Euclidean
plane, with affine equation $\langle n, x\rangle + d = 0$, but they are oriented differently. 
We identify each oriented plane with a special unit dual
quaternion by
\begin{equation*}
  (n, d)\ \longleftrightarrow\ [0, n] + \eps d \in
  \mathcal{S}.
\end{equation*}
Two oriented planes are called \emph{L-parallel} if their oriented unit normal vectors coincide. As in \cite{1stPaper}, all planes considered in this paper are assumed to be pairwise non-L-parallel (unless explicitly stated otherwise). In the following, we will frequently omit the word ``oriented'' for oriented spheres, oriented planes or oriented contact, since in Laguerre geometry we always deal with oriented objects.


\subsection{Cross-ratio, diagonal-ratio and tangent vectors}

\begin{figure}[h]
  \centering
  \begin{overpic}[width=0.3\textwidth]{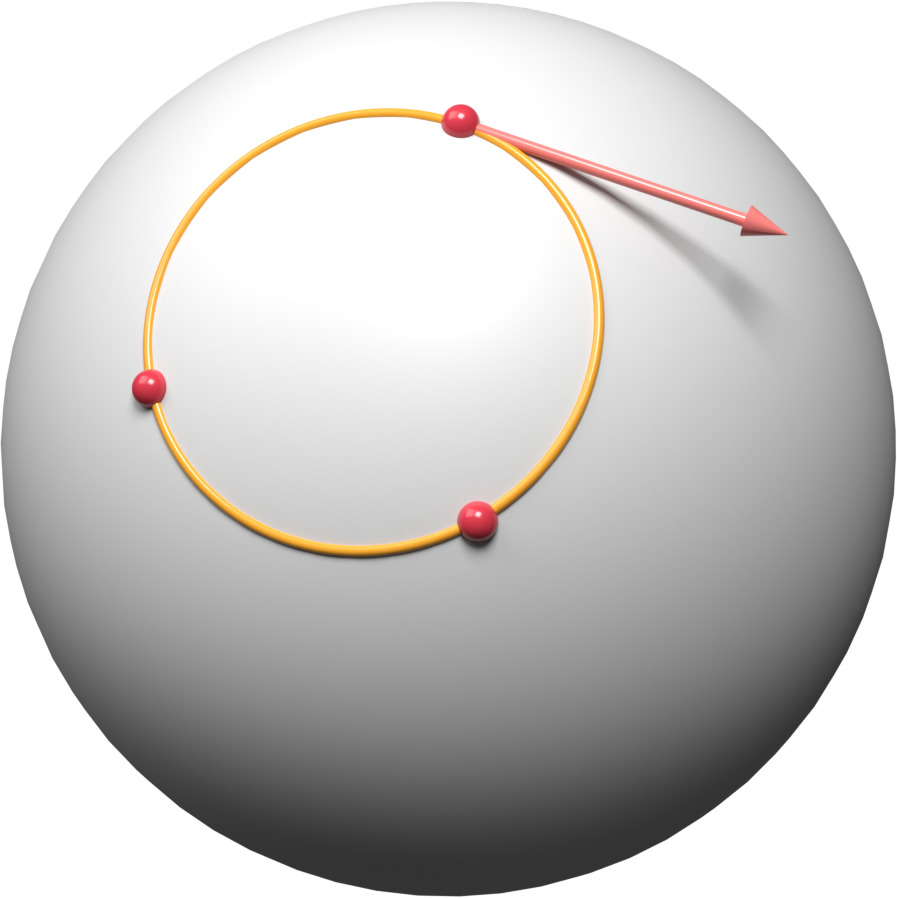}
    \put(2,12){\small$S^2$}
    \put(49,89){\small$n_A$}
    \put(19,53){\small$n_B$}
    \put(57,39){\small$n_C$}
    \put(78,79){\small$t_{cb}$}
    \put(62,62){\small$k$}
    \end{overpic}
  \caption{The end points of the three vectors $n_A, n_B, n_C$
  lie on the unit sphere $S^2$. The vector $t_{cb}$ is tangent to their
  circumcircle $k$ at $n_A$.}
  \label{fig:sab}
\end{figure}

For four special unit dual quaternions $a,b,c,d\in\mathcal S$ the cross-ratio is defined as
\[
 \crr(a,b,c,d)
 :=
 (a-b)(b-c)^{-1}(c-d)(d-a)^{-1}.
\]
We write
\begin{equation}
 a=n_A+\eps d_A,\qquad
 b=n_B+\eps d_B,\qquad
 c=n_C+\eps d_C,\qquad
 d=n_D+\eps d_D.
 \label{EbenenRepräs}
\end{equation}
For the computations in \cite{1stPaper}, as well as in the present paper, it is convenient to express the cross-ratio in terms of certain tangent vectors to the unit sphere $S^2$ at the point $n_A$. To introduce these vectors, consider first the dual quaternion
\[
 s_{cb}
 :=
 (a-b)^{-1}(b-c)(c-a)^{-1}.
\]
By substituting (\ref{EbenenRepräs}) and by \cite[Lemma~14]{1stPaper},
\begin{equation}
 s_{cb}
 =
 [0,t_{cb}]+\eps\lambda_{cb}
 \label{eq:s-decomp}
\end{equation}

where

\begin{equation}
 t_{cb}
 =
 \frac{n_C-n_A}{|n_C-n_A|^2}
 -
 \frac{n_B-n_A}{|n_B-n_A|^2}
 \in \ImH
 \label{eq:tangent-vector}
\end{equation}

and

\begin{equation}
 \lambda_{cb}
 =
 \frac{d_A-d_C}{|n_A-n_C|^2}
 +
 \frac{d_B-d_A}{|n_B-n_A|^2}
 \in \R
 \label{eq:lambda}
\end{equation}
Geometrically, the vector $t_{cb}$ is tangent at $n_A$ to the circle through $n_A,n_B,n_C$ on the unit sphere $S^2$ (see Figure~\ref{fig:sab}).
We use the same notation for tangent vectors with arbitrary indices in place of $b$ and $c$, but always rooted at $n_A$. The definitions \eqref{eq:tangent-vector} and \eqref{eq:lambda} imply the antisymmetry relations $t_{xy}=-t_{yx}$ and $\lambda_{xy}=-\lambda_{yx}$. Moreover, \eqref{eq:tangent-vector} yields the following relation, which we will use repeatedly.

\begin{lemma}
\label{lem:t-relation}
For any three indices $x,y,z$,
\[
 t_{xy}+t_{yz}=t_{xz}.
\]
\end{lemma}

\begin{proof}
By writing
\[
 N_X:=\frac{n_X-n_A}{|n_X-n_A|^2},
\]
equation (\ref{eq:tangent-vector}) takes the form $t_{xy}=N_X-N_Y$. Therefore
\[
 t_{xy}+t_{yz}
 =
 (N_X-N_Y)+(N_Y-N_Z)
 =
 N_X-N_Z
 =
 t_{xz}.
\]
\end{proof}

Since all tangent vectors $t_{xy}$ lie in the tangent plane of $S^2$ at $n_A$, the following elementary consequence of quaternion multiplication will prove useful later.
\begin{lemma} \label{eq:coplanar-triple}
Let $u,v,w\in\ImH$ represent coplanar vectors. Then
\[
 uvw
 =
 wvu.
\]
\end{lemma}

\begin{proof}
We compute both sides separately.
\[
 uvw
  =
[-\langle u,v\rangle,u\times v] w
 =  -\langle u,v\rangle w
 + [- \langle u \times v, w \rangle, (u \times v) \times w] 
 \]
 Since $u,v,w$ are coplanar, $u \times v$ is orthogonal to their common plane, and therefore $\langle u \times v, w \rangle = 0$. Expanding $(u \times v) \times w$ using the vector triple-product identity, we get
  
 \[
  uvw = 
 -\langle u,v\rangle w
 +
 \langle u,w\rangle v
 -
 \langle v,w\rangle u
 \]
 Analogously
 \[ 
 wvu = 
 -\langle w,v\rangle u
 +
 \langle w,u\rangle v
 -
 \langle v,u\rangle w,
 \]
 which coincides with the expression for $uvw$, since the scalar product is symmetric.
 
\end{proof}

Using (\ref{eq:s-decomp}), the cross-ratio can be written as 
\begin{equation}
 \crr(a,b,c,d)
 =
 \frac{1}{|t_{cb}|^2}
 \left(
 t_{cb}t_{dc}
 +
 \eps[0,\lambda_{dc}t_{cb}+\lambda_{bc}t_{dc}]
 \right)
 \label{eq:cr-tangent}
\end{equation}
\cite[Eq.~(10)]{1stPaper}.
This representation yields the geometric classification of four planes obtained in our previous paper.

\begin{theorem}[{\cite[Theorem~16]{1stPaper}}]
\label{thm:cr-classification}
Let
\[
 \crr(a,b,c,d)
 =
 [r,n]+\eps[0,v],
 \qquad
 r\in\R,\quad n,v\in\R^3.
\]
Then
\[
\begin{array}{r l c l}
\textnormal{(i)}
&
n=0,\ v=0
&
\Longleftrightarrow
&
A,B,C,D \text{ touch a rotational cone},
\\[1mm]
\textnormal{(ii)}
&
n\neq0
&
\Longleftrightarrow
&
A,B,C,D \text{ touch a unique sphere},
\\[1mm]
\textnormal{(iii)}
&
n=0,\ v\neq0
&
\Longleftrightarrow
&
A,B,C,D \text{ touch no common sphere}.
\end{array}
\]
\end{theorem}

\begin{figure}[H] 
  \begin{overpic}[width=.98\textwidth]{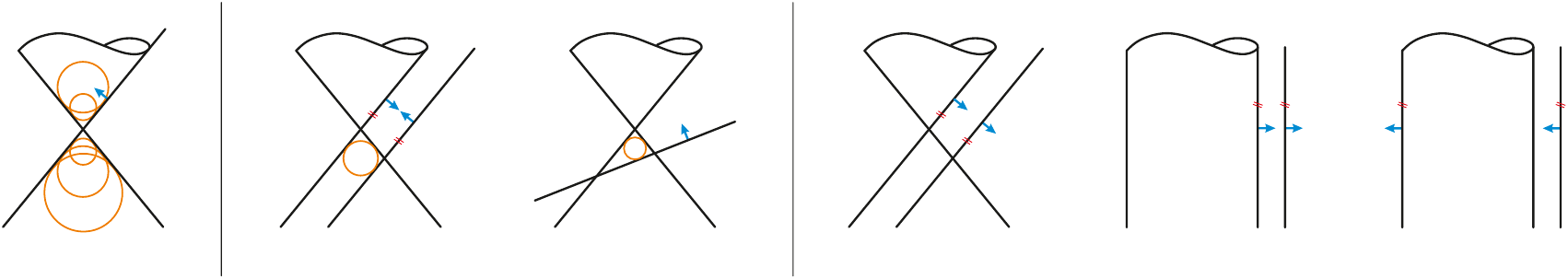}
    \begin{footnotesize}
      \put(2.5,13.5){$k$}
      \put(7.5,10.5){$D$}
      \put(20.25,13.5){$k$}
      \put(28,10.5){$D$}
      \put(38,13.5){$k$}
      \put(46.5,10.5){$D$}
      \put(56.75,13.5){$k$}
      \put(64.5,10.5){$D$}
      \put(72.75,13.5){$k$}
      \put(82.5,10.5){$D$}
      \put(90.5,13.5){$k$}
      \put(100.0,10.5){$D$}
      \put(2,0){\small\bf Case (i)}
      \put(27,0){\small\bf Case (ii)}
      \put(72,0){\small\bf Case (iii)}
    \end{footnotesize}
  \end{overpic}
  \caption{Any three planes $A,
  B, C$ which are pairwise non-L-parallel envelope a
  rotational cone or cylinder $k$. There are three essentially different
  positions of a fourth plane $D$ with respect to $k$. {\bf Case (i):} $D$
  is another tangent plane of that cone $k$ in which case there are
  infinitely many spheres in oriented contact with the four planes. 
  {\bf Case (ii):} $D$ is not L-parallel to any tangent plane in
  which case there is exactly one sphere in oriented contact with the four
  planes.
  {\bf Case (iii):} $D$ is L-parallel but distinct from a tangent
  plane of $k$ in which case there is no sphere in oriented contact with
  the four planes.}
  \label{fig:cases_foto}
\end{figure}

Figure~\ref{fig:cases_foto} illustrates the three cases of Theorem~\ref{thm:cr-classification}. Here and throughout the paper, the term ``rotational cone'' also includes circular cylinders, as cones with their vertex at infinity.

Finally, we recall from \cite{1stPaper} the ratio which is the main object of this paper. For five special unit dual quaternions,
\begin{equation*}
    \drr(a, b, c, d, e) 
    := 
    (a - b) (b - e)^{-1} (e - a) (a - d)^{-1} (d - e) (e - c)^{-1} 
    (c - d) (d - b)^{-1} (b - c) (c - a)^{-1}
    \end{equation*}
is called the \emph{diagonal-ratio} of $a,b,c,d,e \in \mathcal S$. 
We recall the following properties of the diagonal-ratio.

\begin{lemma}[{\cite[Lemma~18]{1stPaper}}] \label{eq:dr-factorization}
The diagonal-ratio factorizes into three cross-ratios:
\[
 \drr(a,b,c,d,e)
 =
 \crr(a,b,e,d)\,
 \crr(a,e,c,d)\,
 \crr(a,d,b,c).
\]
\end{lemma}

\begin{corollary}[{\cite[Corollary~19]{1stPaper}}]
\label{cor:real-dr-cone}
If five oriented planes envelope a common rotational cone, then their diagonal-ratio is real.
\end{corollary}

\begin{lemma}[{\cite[Lemma~21]{1stPaper}}]
\label{lem:dr-quaternion-parts}
The quaternion-parts of $\drr(a,b,c,d,e)$ and $\drr(a,e,d,c,b)$ coincide. 
\end{lemma}

The theorem whose converse we study here is the following.

\begin{theorem}[{\cite[Theorem~22]{1stPaper}}]
\label{thm:old-direction}
Let $A, B,C, D, E$ be five oriented planes in $\R^3$ which touch a
common oriented sphere. Then the corresponding dual quaternions $a, b, c, d, e \in \mathcal S$ satisfy
\[
 \drr(a,b,c,d,e)
 =
 \drr(a,e,d,c,b).
\]
\end{theorem}

\section{A complete sphericity criterion} \label{Main_Section}

Our aim in this section is to turn the diagonal-ratio permutation criterion from Theorem~\ref{thm:old-direction} into a complete if-and-only-if characterization of sphericity for five oriented planes. For this, we additionally assume that four of the five planes touch a unique sphere. This is not merely a technical restriction. It is the true analogue of the generic Möbius situation: Four non-concyclic points in $\R^3$ determine a unique M-sphere. The
diagonal-ratio criterion then decides whether the fifth point lies on it. So in the Möbius case a ``reference M-sphere'' is available automatically.
In Laguerre geometry, four planes need not determine a sphere at all, as Theorem~\ref{thm:cr-classification} shows.
Therefore, before asking whether the fifth plane touches the sphere
determined by the first four, the existence and uniqueness of such a
reference sphere has to be assumed.
Under this assumption, the diagonal-ratio
criterion has the same geometric interpretation in both sphere geometries:
The ratio remains unchanged under the relevant reversal if and only if the fifth object is incident with the sphere determined by the first four.
Thus, the additional assumption is not a condition that is missing in the generic Möbius setting - it simply asks for what Möbius geometry provides for free. 

Before stating the main theorem, we collect the equivalent forms of the additional assumption, each of which is convenient in a different situation.

\begin{lemma}
\label{lem:assumption}
For four planes $A,B,C,D$, the following statements are equivalent:
\begin{enumerate}
 \item[(1.)] $A,B,C,D$ touch a unique sphere,
 \item[(2.)] the vector part of $\crr(a,b,c,d)$ does not vanish,
 \item[(3.)] $n_A,n_B,n_C,n_D$ do not lie on a common circle of $S^2$,
 \item[(4.)] $t_{cb}$ and $t_{dc}$ are linearly independent.
\end{enumerate}
\end{lemma}

\begin{proof} 

\leavevmode\par
\medskip
\noindent
\makebox[2em][l]{\emph{(1.)}}%
\makebox[2.2em][l]{\emph{$\Longleftrightarrow$}}%
\makebox[2em][l]{\emph{(2.):}} %
This equivalence is the statement of case (ii) of Theorem~\ref{thm:cr-classification}.

\medskip
\noindent
\makebox[2em][l]{\emph{(2.)}}%
\makebox[2.2em][l]{\emph{$\Longleftrightarrow$}}%
\makebox[2em][l]{\emph{(4.):}} %
By \eqref{eq:cr-tangent}, the vector-part $n$ of the cross-ratio is parallel to $t_{cb}\times t_{dc}$. Hence non-vanishing $n$ is equivalent to $t_{cb}$ and $t_{dc}$ being linearly independent.

\medskip
\noindent
\makebox[2em][l]{\emph{(4.)}}%
\makebox[2.2em][l]{\emph{$\Longleftrightarrow$}}%
\makebox[2em][l]{\emph{(3.):}} %
Geometrically, $t_{cb}$ and $t_{dc}$ are tangent vectors to the circumcircle of $n_A,n_B,n_C$ and $n_A,n_C,n_D$ on $S^2$, respectively. Being linearly independent is therefore equivalent to the two circles not coinciding, i.e. the normal vectors $n_A,n_B,n_C,n_D$ not lying on a common circle of $S^2$.

\end{proof}

We will further need one elementary observation on how the tangent vectors $t_{xy}$ and the coefficients $\lambda_{xy}$ change when a plane is moved parallel to itself.

\begin{lemma}
\label{lem:lambda-shift}
Let $A$, $E$ and $\widetilde E$ be oriented planes and let $E$ and $\widetilde E$ be L-parallel with oriented distance $\delta \in \R$, i.e. $d_E=d_{\widetilde E}+\delta$.
Set
\[
 h_E:=\frac1{|n_A-n_E|^2}.
\]
Then, for any plane $X$,
\begin{alignat}{2}
t_{xe}
&= t_{x\widetilde e},
\quad&
t_{ex}
&= t_{\widetilde e x},
\label{eq:t-shift}
\\
\lambda_{xe}
&= \lambda_{x\widetilde e}+h_E\delta,
\qquad&
\lambda_{ex}
&= \lambda_{\widetilde e x}-h_E\delta.
\label{eq:lambda-shift}
\end{alignat}
\end{lemma}

\begin{proof}
Since L-parallelity implies equal normal vectors $n_E=n_{\widetilde E}$, and the definition (\ref{eq:tangent-vector}) of the tangent vectors merely relies on normal vectors, the first line (\ref{eq:t-shift}) follows immediately.
For the second line, we substitute $d_E=d_{\widetilde E}+\delta$ into the definition (\ref{eq:lambda}) and get
\[
\begin{aligned}
 \lambda_{xe}
 &=
 \frac{d_A-d_X}{|n_A-n_X|^2}
 +
 \frac{d_E-d_A}{|n_E-n_A|^2}
\\
 &=
 \frac{d_A-d_X}{|n_A-n_X|^2}
 +
 \frac{d_{\widetilde E}-d_A}{|n_E-n_A|^2}
 +
 \frac{\delta}{|n_E-n_A|^2}
\\
 &=
 \lambda_{x\widetilde e}+h_E\delta,
\end{aligned}
\]
and analogously for $\lambda_{ex}$.

\end{proof}

\begin{figure}[h]
  \centering
  \begin{overpic}[width=0.35\textwidth]{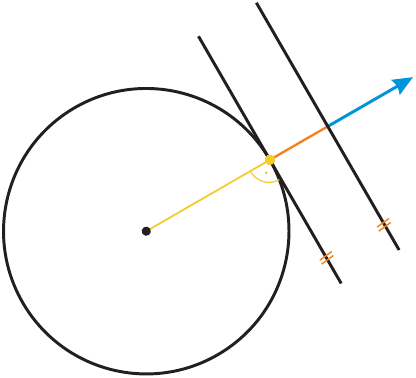}
    \put(15,12){\small$s$}
    \put(87,60){\textcolor[RGB]{0,146,202}{\small$n_E$}}
    \put(64,89.5){\small$E$}
    \put(40,80){\small$\widetilde{E}$}
    \put(72,51){\textcolor[RGB]{255,125,36}{\small$\delta$}}
    \end{overpic}
  \caption{The plane $\widetilde{E}$ touches the common sphere $s$ of $A,B,C,D$ and is L-parallel to $E$.}
  \label{fig:E_schlange}
\end{figure}

We can now prove the complete criterion.

\begin{theorem}
\label{thm:main}
Let $A, B,C, D, E$ be five oriented planes in $\R^3$ and let $A,B,C,D$ touch a unique sphere. Then
\[
 A,B,C,D,E
 \text{ touch a common sphere}
\]
if and only if
\[
 \drr(a,b,c,d,e)
 =
 \drr(a,e,d,c,b)
\]
for the corresponding dual quaternions $a, b, c, d, e \in \mathcal S$.
\end{theorem}

\begin{proof}
The implication from left to right is the statement of Theorem~\ref{thm:old-direction}, since the additional assumption for $A,B,C,D$ is not needed in this direction. Therefore, it remains to prove the converse. 

Assume $\drr(a,b,c,d,e) = \drr(a,e,d,c,b)$. We denote the unique sphere touching $A,B,C,D$ by $s$ and argue by contradiction, i.e. suppose that $E$ does not touch $s$. Then there exists a plane $\widetilde{E}$ L-parallel to $E$ which touches $s$. The corresponding special unit dual quaternion is
\[
\widetilde e = n_{\widetilde E} + \eps d_{\widetilde E},
\]
where $n_{\widetilde E}=n_E$ and
$d_E=d_{\widetilde E}+\delta$ for some $\delta \neq 0$. $E$ and $\widetilde E$ only differ by their distance $\delta$ (see Figure~\ref{fig:E_schlange}).


Define
\[
 \Delta(p)
 :=
 \drr(a,b,c,d,p)
 -
 \drr(a,p,d,c,b)
\]
for an arbitrary plane $p \in \mathcal S$.
Our first goal is to express $\Delta(e)$ in terms of $\Delta(\widetilde e)$ and $\delta$. By Lemma~\ref{eq:dr-factorization}, the first diagonal-ratio in $\Delta(e)$ factors into
\[
 \drr(a,b,c,d,e)
 =
 C_1(e)C_2(e)C_3,
\]
where
\[
\begin{aligned}
 C_1(e)&:=\crr(a,b,e,d),
\\
 C_2(e)&:=\crr(a,e,c,d),
\\
 C_3&:=\crr(a,d,b,c).
\end{aligned}
\]
Using the representation \eqref{eq:cr-tangent} of the cross-ratio via tangent vectors $t_{xy}$ we get
\[
\begin{aligned}
 C_1(e)
 &=
 \frac{1}{|t_{eb}|^2}
 \left(
 t_{eb}t_{de}
 +
 \eps[0,\lambda_{de}t_{eb}+\lambda_{be}t_{de}]
 \right),
 \\
 C_2(e)
 &=
 \frac{1}{|t_{ce}|^2}
 \left(
 t_{ce}t_{dc}
 +
 \eps[0,\lambda_{dc}t_{ce}+\lambda_{ec}t_{dc}]
 \right),
 \\
 C_3
 &=
 \frac{1}{|t_{bd}|^2}
 \left(
 t_{bd}t_{cb}
 +
 \eps[0,\lambda_{cb}t_{bd}+\lambda_{db}t_{cb}]
 \right).
 \end{aligned}
\]
Then Lemma~\ref{lem:lambda-shift} yields
\[
\begin{aligned}
 C_1(e)
 &=
 C_1(\widetilde e)
 +
 \eps\delta
 \frac{h_E}{|t_{eb}|^2}
 (t_{eb}+t_{de}),
\\
 C_2(e)
 &=
 C_2(\widetilde e)
 -
 \eps\delta
 \frac{h_E}{|t_{ce}|^2}
 t_{dc},
 \end{aligned}
\]
whereas $C_3$ remains unchanged, since it does not depend on e.

Consequently,
\begin{equation} \label{dr1:in:mainproof}
\begin{aligned}
 \drr(a,b,c,d,e)
 =
 \drr(a,b,c,d,\widetilde e)
 +
 \eps\delta
 \frac{h_E}{
 |t_{eb}|^2|t_{ce}|^2|t_{bd}|^2
 }
 \mathcal R_1,
\end{aligned}
\end{equation}
where
\[
\begin{aligned}
 \mathcal R_1
 :={}&
 -t_{eb}t_{de}t_{dc}t_{bd}t_{cb}
\\
 &+
 (t_{eb}+t_{de})t_{ce}t_{dc}t_{bd}t_{cb}.
\end{aligned}
\]

For the reversed diagonal-ratio we analogously compute
\begin{equation} \label{dr2:in:mainproof}
\begin{aligned}
 \drr(a,e,d,c,b)
 =
 \drr(a,\widetilde e,d,c,b)
 +
 \eps\delta
 \frac{h_E}{
 |t_{eb}|^2|t_{ce}|^2|t_{bd}|^2
 }
 \mathcal R_2,
\end{aligned}
\end{equation}
with
\[
\begin{aligned}
 \mathcal R_2
 :={}&
 -t_{cb}t_{db}t_{cd}t_{ec}t_{de}
\\
 &+
 t_{be}t_{cb}t_{db}t_{cd}(t_{ec}+t_{de}).
\end{aligned}
\]

Finally, we set $\alpha := |t_{eb}|^2|t_{ce}|^2|t_{bd}|^2$ in (\ref{dr1:in:mainproof}) and (\ref{dr2:in:mainproof}), and substitute the two diagonal-ratios back into
\begin{equation}
\begin{aligned}
\Delta(e)
&=
\drr(a,b,c,d,e)-\drr(a,e,d,c,b)
\\
&=
\drr(a,b,c,d,\widetilde e)
-
\drr(a,\widetilde e,d,c,b)
+
\eps\delta\frac{h_E}{\alpha}
(\mathcal R_1-\mathcal R_2)
\\
&=
\Delta(\widetilde e)
+
\eps\delta\frac{h_E}{\alpha}\mathcal R,
\end{aligned}
\label{eq:delta-shift}
\end{equation}
where
\[
\begin{aligned}
 \mathcal R
 :=
 \mathcal R_1-\mathcal R_2
 ={}&
 -t_{eb}t_{de}t_{dc}t_{bd}t_{cb}
 +(t_{eb}+t_{de})t_{ce}t_{dc}t_{bd}t_{cb}
\\
 &+
 t_{cb}t_{db}t_{cd}t_{ec}t_{de}
 -t_{be}t_{cb}t_{db}t_{cd}(t_{ec}+t_{de}).
\end{aligned}
\]

Observe that by assumption $\Delta(e) = 0$, and since $A,B,C,D,\widetilde E$ touch the common sphere $s$, by Theorem~\ref{thm:old-direction}, also $\Delta(\widetilde e)=0$. Thus, (\ref{eq:delta-shift}) becomes

\begin{equation} \label{kritischeGlg}
0 =
\eps\delta\frac{h_E}{\alpha}\mathcal R.
\end{equation}
By definition, $h_E, \alpha > 0$. Hence, to complete the proof, we have to show that $\mathcal{R} \neq 0$, which will force $\delta = 0$ and thus $E=\widetilde E$.

To simplify $\mathcal R$, we first use
\[
 t_{eb}+t_{de}=t_{db},
 \qquad
 t_{ec}+t_{de}=t_{dc},
\]
which follows from Lemma~\ref{lem:t-relation}, and factor the common right factor $t_{dc}t_{bd}t_{cb}$ out to get
\begin{equation*}\
\begin{aligned}
 \mathcal R
 ={}&
 (-t_{eb}t_{de} + t_{db}t_{ce}) t_{dc}t_{bd}t_{cb}
\\
 &+
 t_{cb}t_{db}t_{cd}t_{ec}t_{de}
 -t_{be}t_{cb}t_{db}t_{cd}t_{dc}.
\end{aligned}
\end{equation*}
Then, we repeatedly use the same strategy: using Lemma~\ref{lem:t-relation}, we expand tangent vectors in a suitable way (for example, $t_{ce}=t_{de}+t_{cd}$), and then multiply out or factor terms so that tangent vectors with the same indices become adjacent in the products. 
In this way, we can use $t_{xy}^2 = -|t_{xy}|^2$ to replace quaternion products with real numbers and therefore notably simplify the expression for $\mathcal R$ to
\[
\begin{aligned}
 \mathcal R
 ={}&
 -|t_{de}|^2 t_{dc}t_{bd}t_{cb}  +  |t_{cd}|^2 |t_{bd}|^2 t_{cb}
\\
 & +
 |t_{cd}|^2 t_{cb}t_{db}t_{de}  +  |t_{ed}|^2 t_{cb}t_{db}t_{cd}
- |t_{cd}|^2 t_{be}t_{cb}t_{db}.
\end{aligned}
\]
Factoring $|t_{de}|^2$ and $|t_{cd}|^2$ out yields
\[
\begin{aligned}
 \mathcal R
 ={}&
 |t_{de}|^2 (-t_{dc}t_{bd}t_{cb}  +  t_{cb}t_{db}t_{cd})
\\
 +
 & |t_{cd}|^2 (|t_{bd}|^2 t_{cb}  +  t_{cb}t_{db}t_{de} - t_{be}t_{cb}t_{db}).
\end{aligned}
\]
With the same strategy as before (i.e. expanding $t_{cb}$ and $t_{de}$ via Lemma~\ref{lem:t-relation} and turning squares of tangent vectors into real numbers), the bracket in the first line vanishes and the second bracket  simplifies such that
\[
 \mathcal R
 =
 -|t_{cd}|^2 (t_{cb}t_{db}t_{eb} + t_{be}t_{cb}t_{db}).
\]
The three vectors $t_{cb},t_{db},t_{eb}$ lie in a common tangent plane of $S^2$. Hence Lemma~\ref{eq:coplanar-triple} gives
\[
 t_{cb}t_{db}t_{eb}
 =
 t_{eb}t_{db}t_{cb}.
\]
Now, with $t_{be} = -t_{eb}$ we can write
\begin{equation} \label{R_gekuerzt}
\begin{aligned}
 \mathcal R
 &=
 -|t_{cd}|^2 (t_{eb}t_{db}t_{cb} - t_{eb}t_{cb}t_{db})
 \\
 &= -|t_{cd}|^2 t_{eb} (t_{db}t_{cb} - t_{cb}t_{db}).
 \end{aligned}
\end{equation}
Since neither $|t_{cd}|^2$ nor $t_{eb}$ can be zero, we see that $\mathcal{R} = 0$ if and only if 
$t_{db}$ and $t_{cb}$ commute. That is equivalent to them being linearly dependent, which by Lemma~\ref{lem:assumption} is a contradiction to our assumption about $A,B,C,D$ touching a unique sphere.
Therefore, $\mathcal R \neq 0$ which forces $\delta = 0$ because of (\ref{kritischeGlg}). This means $E = \widetilde E$ touches the common sphere $s$ with $A,B,C,D$.

\end{proof}

\begin{remark}
\label{rem:defect}
From the proof of the theorem, we find that even if $E$ fails to touch the common sphere $s$ with $A,B,C,D$, i.e. the difference $\Delta(e)$ of the diagonal-ratios is not zero, it still gives us a measurement of how far $E$ is away from being a tangent plane of $s$: the coefficient of $\eps$ in $\Delta(e) = \eps\delta\frac{h_E}{\alpha}\mathcal R$ is up to the non-zero quaternionic factor $\frac{h_E}{\alpha}\mathcal R$ exactly the oriented displacement $\delta$ of $E$ from the L-parallel tangent plane $\widetilde E$ of $s$. So the diagonal-ratio criterion gives slightly more than a mere yes-or-no test for sphericity.
\end{remark}


The additional assumption in Theorem~\ref{thm:main} on four of the five planes is essential. Without it, the permutation property of the diagonal-ratio is not sufficient for sphericity, as we discuss below.

\subsection{The 
degenerate cases}

The additional assumption in Theorem~\ref{thm:main} that four of the five planes touch a unique sphere is precisely case~(ii) of Theorem~\ref{thm:cr-classification}. The excluded cases~(i) and~(iii), corresponding to infinitely many or no common spheres, are the two degenerate cases. The following example shows that in both of them the permutation property of the diagonal-ratio may hold without sphericity.


\begin{example}
\label{ex:counterexample}
Consider the five oriented planes $A,B,C,D,E$ with unit normal vectors and distances from the origin as follows:
\[
\begin{array}{rcl@{\qquad\qquad}rcl}
n_A & = & (1,0,0),  & d_A & = & 0,\\
n_B & = & (0,1,0),  & d_B & = & 0,\\
n_C & = & (-1,0,0), & d_C & = & 1,\\
n_D & = & (0,-1,0), & d_D & = & 1,\\
n_E & = & (\frac{1}{\sqrt2},\frac{1}{\sqrt2},0), & d_E & = & 0.
\end{array}
\]

Thus, the corresponding special unit dual quaternions are
\[
 a=(1,0,0), \quad
b=(0,1,0), \quad
 c=(-1,0,0)+\eps, \quad
d=(0,-1,0)+\eps, \quad
e = (\frac{1}{\sqrt2},\frac{1}{\sqrt2},0).
\]
The first four planes touch a rotational cylinder (with vertical axis through the point $(\frac12,\frac12,0)$).
Since the fifth plane $E$ is L-parallel to, but distinct from, a tangent plane of this cylinder, there is no sphere touching all five planes. 
Nevertheless, direct computation gives
\[
 \drr(a,b,c,d,e)
 =
 -\frac12
 +
 \eps
 \left(
 0,
 1-\frac1{\sqrt2},
 0
 \right)
 =
 \drr(a,e,d,c,b).
\]

In this example the first four planes $A,B,C,D$ in the diagonal-ratio 
touch infinitely many spheres, which corresponds to case (i) of Theorem~\ref{thm:cr-classification}. The other possible degeneracy (no sphere for the four planes, i.e. case (iii)) also produces the same problem, i.e. a permutable diagonal-ratio despite the absence of a common sphere. To see this, consider the same five planes as above 
but choose $A,B,C,E$ as the first four in the diagonal-ratio. Since $E$ does not touch the cylinder
enveloped by $A,B,C$, these four planes have no common sphere and therefore fall into case (iii) of
Theorem~\ref{thm:cr-classification}. Despite all five planes having no common sphere, we get
\[
 \drr(a,b,c,e,d)
 =
 \frac32+\sqrt2
 =
 \drr(a,d,e,c,b).
\]
\end{example}


Example~\ref{ex:counterexample} therefore shows that both cases of Theorem~\ref{thm:cr-classification} in which four planes fail to determine a unique sphere may lead to the permutation property of the diagonal-ratio, although the five planes do not touch a common sphere.
Thus, case~(ii), in which four planes determine a unique sphere, appears as a natural setting for the converse established in Theorem~\ref{thm:main}.

The computations in the proof of Theorem~\ref{thm:main} also explain the cone case of Example~\ref{ex:counterexample} completely.

\begin{proposition}
\label{prop:cone}
Let $A,B,C,D$ be four oriented planes which touch a rotational cone. Then, for an arbitrary fifth plane $E$,
\[
 \drr(a,b,c,d,e)
 =
 \drr(a,e,d,c,b).
\]
\end{proposition}

\begin{proof}

Choose an arbitrary sphere $s$ from the one-parameter family of spheres touching the cone, and let $\widetilde E$ be its tangent plane L-parallel to $E$. Then
\[
\Delta(\widetilde e)=0
\]
by Theorem~\ref{thm:old-direction}.

Since $A,B,C,D$ touch a rotational cone, their normal vectors lie on a circle on $S^2$. Hence the tangent vectors $t_{cb}$ and $t_{db}$ at $n_A$ are linearly dependent, so their quaternionic representatives commute. Equation (\ref{R_gekuerzt}) therefore yields
\[
\mathcal R = 0.
\]

Thus, $\Delta(e)$ from (\ref{eq:delta-shift}) becomes
\[
 \Delta(e)=\Delta(\widetilde e) + \eps\delta\frac{h_E}{\alpha}\mathcal R= 0.
\]
\end{proof}

Proposition~\ref{prop:cone} shows that in the cone case the diagonal-ratio permutation property loses its ability to distinguish the position of the fifth plane. This is stronger than Example~\ref{ex:counterexample}: As soon as four of five given planes touch a common cone, the criterion is always satisfied, independent of the position of the fifth plane $E$.
Consequently, the permutation property may occur in any of the three possible scenarios: $E$ either also touches the cone, in which case the five
planes touch infinitely many common spheres; it may touch exactly one
sphere of the corresponding one-parameter family; or it touches no
common sphere with $A,B,C,D$ at all.

Furthermore, this reveals a fundamental difference between the degenerate cases in Möbius and Laguerre geometry: If four points are concyclic in Möbius geometry, they lie on a one-parameter family of M-spheres,
and every fifth point is incident with at least one member of this
family. 
Hence the diagonal-ratio permutation criterion remains an
equivalence also in this degenerate case: depending on the position of
the fifth point, there is either a unique common M-sphere or
a one-parameter family of them.

For the Laguerre geometric case of four planes touching a rotational cone, the situation is
different. Proposition~\ref{prop:cone} shows that the permutation
property is again automatically satisfied, but an arbitrary fifth
plane need not touch any sphere of the corresponding one-parameter
family. Thus, in Laguerre geometry the same algebraic condition for the diagonal-ratio may correspond to either infinitely many, one or no common spheres. In addition,
case~\textnormal{(iii)} of Theorem~\ref{thm:cr-classification}, in which
four planes already touch no common sphere at all, has no analogue for
four points in Möbius geometry.

To keep track of all these possibilities, in the following section we classify all the resulting scenarios.

\section{Classification for five planes}

The cross-ratio classification for four planes in Theorem~\ref{thm:cr-classification} and the diagonal-ratio criterion of Theorem~\ref{thm:main} can now be combined to distinguish all possible numbers of common spheres of five planes.

Fix the three planes $A,B,C$ and write
\[
 \crr_D:=\crr(a,b,c,d),
 \qquad
 \crr_E:=\crr(a,b,c,e).
\]
We say that $\crr_D$ or $\crr_E$ is of type I, II or III according to the three cases of Theorem~\ref{thm:cr-classification}.

\begin{corollary}
\label{cor:classification}
The number of spheres touching $A,B,C,D,E$ is given by

\[
\begin{array}{cc|ccc}

\multicolumn{2}{c}{}
&
\multicolumn{3}{c}{\crr_E}
\\

\multicolumn{2}{c|}{}
&
\text{type I}
&
\text{type II}
&
\text{type III}
\\
\hline

\multirow{3}{*}{\rotatebox[origin=c]{90}{$\crr_D$}}
&
\text{type I}
&
\infty
&
1
&
0
\\[1mm]

&
\text{type II}
&
1
&
*
&
0
\\[1mm]

&
\text{type III}
&
0
&
0
&
0
\end{array}
\]
where
\[
*
=
\begin{cases}
1,
&
\text{if }
\drr(a,b,c,d,e)=\drr(a,e,d,c,b),
\\
0,
&
\text{otherwise}.
\end{cases}
\]
\end{corollary}

\begin{proof}
The three planes $A,B,C$ envelope a cone $k$, i.e. touch a one-parameter family of spheres.
According to Theorem~\ref{thm:cr-classification}, the type of
$\crr_D$ describes the position of the fourth plane $D$ with respect to this
family: in type~I, $D$ touches every sphere of the family; in type~II,
it selects a unique sphere; and in type~III, it touches none of them.
The same interpretation applies to $\crr_E$ and the plane $E$.

Therefore, every row or column containing type~III yields no common
sphere for all five planes, since already the corresponding quadruple
of planes has no common sphere.

Next, consider the entries where at least one of the two cross-ratios is of type~I.
If both $\crr_D$ and $\crr_E$ are of type~I, then both $D$ and $E$
touch the cone $k$ enveloped by $A,B,C$. Hence all
five planes envelope the same cone and touch its one-parameter family
of inscribed spheres.

If only one of the two cross-ratios is of type~I, let, w.l.o.g., $\crr_D$ be of type~I and $\crr_E$ of type~II. Then
$A,B,C,D$ touch the whole one-parameter family $k$, whereas $E$ selects a
unique sphere from this family. This sphere is therefore the unique
sphere touching all five planes. The case in which $\crr_E$ is of
type~I and $\crr_D$ of type~II is analogous.

Lastly, we look at the case of both cross-ratios being of type~II. Then each quadruple $A,B,C,D$ and $A,B,C,E$ touches a unique sphere $s_D$ and $s_E$, respectively. By Theorem~\ref{thm:main}, these spheres coincide into a unique sphere for all five planes, if and only if $\drr(a,b,c,d,e) = \drr(a,e,d,c,b)$. If not, then naturally there can be no common sphere for all five.

\end{proof}

\begin{remark}
\leavevmode\par
\begin{itemize}
    \item[(a.)] The classification table shows the precise role of the diagonal-ratio. Only in the type~II/type~II case the two cross-ratio types do not suffice, because they do not determine whether the uniquely selected spheres of the two plane-quadruples coincide, and the diagonal-ratio criterion is additionally needed.
    \item[(b.)] The table further highlights the necessity of the new assumption in Theorem~\ref{thm:main}: without it the diagonal-ratio permutation property is compatible with all three possible numbers $0$, $1$, and $\infty$ of common spheres since by Proposition~\ref{prop:cone} it is satisfied for all the cases in the first row and first column of the table.
\end{itemize}

\end{remark}


The classification above leaves one natural question open: 
whether reality of the diagonal-ratio, similar to reality of the cross-ratio, can determine the sphericity type of a five-plane configuration or further refine this sphericity classification. 
The short answer is: no. We explain why in the following.

\subsection{Reality of the diagonal-ratio}

For four oriented planes, reality of the cross-ratio has a direct
geometric meaning: by Theorem~\ref{thm:cr-classification}, it
characterizes the cone case and hence the existence of a
one-parameter family of common spheres.
For five planes, we already know from Corollary~\ref{cor:real-dr-cone} that a common rotational cone implies a real diagonal-ratio. Since the classification above is based on the cross-ratio types together with the diagonal-ratio permutation property, it is therefore natural to ask whether reality of the diagonal-ratio can further refine this classification.

We first observe that reality of the diagonal-ratio automatically
implies the permutation property.

\begin{proposition}
\label{lem:real-dr}
Let $a,b,c,d,e \in \mathcal{S}$ and set
\[
\drr_1:=\drr(a,b,c,d,e),
\qquad
\drr_2:=\drr(a,e,d,c,b).
\]
Then
\[
\drr_1\in\R
\quad\Longleftrightarrow\quad
\drr_2\in\R.
\]
Whenever this is the case, 
\[
\drr_1 = 
\drr_2.
\]
\end{proposition}

\begin{proof}

For $u,v\in\mathcal S$, we abbreviate
\[
x_{uv}:=u-v.
\]
The quaternion-part of $x_{uv}$ is purely
imaginary, whereas its dual part is real. Hence its total conjugate is
\begin{equation} \label{x_uv:conj}
x_{uv}^\diamond=x_{vu}.
\end{equation}

By the definition of the diagonal-ratio
\[
\drr_1 = x_{ab} x_{be}^{-1} x_{ea} x_{ad}^{-1} x_{de} x_{ec}^{-1} x_{cd} x_{db}^{-1} x_{bc} x_{ca}^{-1}
\]
and with (\ref{conj:of:product}), (\ref{conj:of:inv}) and (\ref{x_uv:conj}) the total conjugate is
\[
\drr_1^\diamond =x_{ac}^{-1}x_{cb}x_{bd}^{-1}x_{dc}
x_{ce}^{-1}x_{ed}x_{da}^{-1}
x_{ae}x_{eb}^{-1}x_{ba}.
\]

Now set
\[
P:=x_{ae}x_{eb}^{-1}x_{ba},
\qquad
Q:=
x_{ac}^{-1}x_{cb}x_{bd}^{-1}x_{dc}
x_{ce}^{-1}x_{ed}x_{da}^{-1}.
\]
Then $\drr_1^\diamond$ reads
\begin{equation}\label{D1_conj}
\drr_1^\diamond = QP.
\end{equation}

The second diagonal-ratio on the other hand is
\begin{equation} \label{D2:via:PQ}
\drr_2 = x_{ae} x_{eb}^{-1} x_{ba} x_{ac}^{-1} x_{cb} x_{bd}^{-1} x_{dc} x_{ce}^{-1} x_{ed} x_{da}^{-1} = PQ.
\end{equation}

Combining (\ref{D1_conj}) and (\ref{D2:via:PQ}) yields
\begin{equation} \label{D2:via:D1}
\drr_2
=
P \drr_1^\diamond P^{-1}.
\end{equation}

Now assume $\drr_1=r\in\R$. Since $\drr_1^\diamond=r$ and real
numbers commute with all dual quaternions, (\ref{D2:via:D1}) gives
\[
\drr_2
=
PrP^{-1}
=
r
=
\drr_1.
\]
Analogously, if $\drr_2=r\in\R$, then
\[
\drr_1^\diamond
=
P^{-1}rP
=
r,
\]
and the involutivity (\ref{conj:involutivity}) of the total conjugate yields $\drr_1=r$.

\end{proof}

Thus, reality of either diagonal-ratio is a sufficient condition for
the permutation property. One might therefore expect this stronger
condition to restrict the possible sphericity types. Surprisingly,
this is not the case.

\begin{proposition}
\label{prop:real-dr}
A real diagonal-ratio is compatible with each of the three possible
numbers
\[
0,\qquad 1,\qquad \infty
\]
of common spheres.
\end{proposition}

\begin{proof}
For the case of no common sphere, consider Example~\ref{ex:counterexample}, where $\drr(a,b,c,e,d)
=
\drr(a,d,e,c,b)
=
\frac32+\sqrt2
\in\R.$

For exactly one common sphere, consider the five tangent planes of the
unit sphere with
\[
n_A=(0,0,1),
\quad
n_B=(1,0,0),
\quad
n_C=(0,1,0),
\quad
n_D=(-1,0,0),
\quad
n_E=(0,-1,0),
\]
\[
d_A=d_B=d_C=d_D=d_E=-1.
\]
Direct computation gives $\drr(a,b,c,d,e)
=
\drr(a,e,d,c,b)
=
\frac12
\in\R.$

Finally, any five planes enveloping a cone have a real diagonal-ratio by Corollary~\ref{cor:real-dr-cone}. This gives the case of infinitely many
common spheres.

\end{proof}

Thus, the geometric implications and limitations of a real diagonal-ratio can be summarized in three points:
\begin{itemize}
    \item \textbf{Cone configurations.}
    By Corollary~\ref{cor:real-dr-cone}, five planes enveloping a common rotational cone have a real diagonal-ratio, but the converse fails by Proposition~\ref{prop:real-dr}.

    \item \textbf{Sphericity under the additional assumption.}
    Under the additional assumption of Theorem~\ref{thm:main}, reality implies the permutation property by Proposition~\ref{lem:real-dr} and therefore guarantees a unique common sphere. Unlike the permutation property, however, reality is sufficient but not necessary for sphericity, as one can see, for example, by replacing $n_E$ by $(0,0,-1)$ in the sphere configuration used in the proof of Proposition~\ref{prop:real-dr}. This preserves the unique common sphere but gives $\drr(a,b,c,d,e)= n_E \notin \mathbb{R}$.

    \item \textbf{Counterexamples of the unrestricted converse.}
    Reality of the diagonal-ratio does not even identify counterexamples of the unrestricted converse, since configurations in which the permutation property holds although no common sphere exists, may have either a real or a non-real diagonal-ratio. In particular, the five planes in Example~\ref{ex:counterexample} have no common sphere and satisfy the permutation property, while the diagonal-ratio is non-real in the original ordering and real after reordering.
\end{itemize}

Hence, unlike reality of the cross-ratio for four planes, reality of the diagonal-ratio alone does not determine the sphericity type of a five-plane
configuration. Its implication for sphericity under the additional assumption is already captured by the permutation criterion.


\section*{Acknowledgments}

The author would like to thank Christian M\"uller and Arvin Rasoulzadeh for fruitful discussions and valuable comments.
This research was funded in whole or in part by the Austrian Science Fund (FWF) [10.55776/I4868]. For open access purposes, the author has applied a CC BY public copyright license to any author accepted manuscript version arising from this submission.
During the preparation of this manuscript, the author used ChatGPT (OpenAI) for language editing, stylistic refinement, and suggestions concerning presentation and structure. All suggestions were critically reviewed by the author, who takes full responsibility for the final manuscript.

\section*{Statements and Declarations}

\textbf{Competing Interests.}
The author declares that she has no financial or non-financial interests that could have influenced this work.


\end{document}